\documentclass[preprint,11pt,1p,nopreprintline]{elsarticle}

\usepackage{hyperref}
\usepackage{amsmath,amssymb,amsopn,amsfonts,mathrsfs,amsbsy,amscd}
\usepackage{longtable}
\usepackage{color}
\usepackage{graphicx}
\usepackage[all,cmtip]{xy}
\usepackage{amsthm}
\usepackage{mathtools}
\usepackage{extarrows}
\usepackage{stmaryrd}
\usepackage{relsize}
\usepackage{MnSymbol}
\theoremstyle{plain}
\newtheorem{theorem}{Theorem}[section]
\newtheorem{proposition}[theorem]{Proposition}
\newtheorem{lemma}[theorem]{Lemma}
\newtheorem{corollary}[theorem]{Corollary}

\newtheorem*{maintheorem}{Main Theorem}
\theoremstyle{definition}

\newcommand{\met}{\langle\cdot\,,\cdot\rangle}
\newcommand{\R}{\mathbb{R}}

\newcommand{\n}{\mathfrak{n}}

\newcommand{\pr}{\operatorname{pr}}

\newcommand{\g}{\mathfrak{g}}

\newcommand{\h}{\mathfrak{h}}

\newcommand{\ad}{\operatorname{ad}}

\newcommand{\LS}{\operatorname{L}}

\numberwithin{equation}{section}

\date{}

\begin{document}
	
	\begin{frontmatter}
		
		\title{\textbf{Left-invariant Codazzi tensor fields on solvable Lie groups are parallel}}
		
		\author[l1,l2]{Charif Bourzik}
		\ead{bourzikcharif@gmail.com}
		\author[l1]{Othmane Dani}
		\ead{othmanedani@gmail.com}
		\author[l1]{Mehdi Nabil}
		\ead{mehdi1nabil@gmail.com}
		\address[l1]{MAIST Laboratory, Faculty of Sciences and Technologies, Cadi Ayyad University, B.P. 549 Gueliz, 40000 Marrakesh, Morocco.}
		\address[l2]{Higher Institute of Nursing and Health Techniques, Marrakesh, Morocco.}

		\begin{abstract}
			$\ $The goal of this paper is to prove that every left-invariant Codazzi tensor field on a connected solvable Riemannian Lie group is parallel.
		\end{abstract}
		
	\end{frontmatter}	
	
	\section{Introduction} \label{Intro}
	Let $(\g,\met)$ be a Euclidean Lie algebra. Recall that the Levi-Civita product of $(\g,\met)$ is the unique bilinear map $\LS^\g:\g\times\g\rightarrow\g$, $(x,y)\mapsto \LS^\g_x y$ satisfying:
	$$[x,y]=\LS^\g_x y-\LS^\g_y x\quad\quad\text{and}\quad\quad \langle \LS^\g_x y,z\rangle=-\langle y,\LS^\g_x z\rangle,$$
	for any $x,y,z\in\g$. Explicitly, the expression of  $\LS^\g$ is provided by Koszul's formula, namely:
	\begin{equation}
		\label{koszul}
		2\langle \LS^\g_x y,z\rangle=\langle[x,y],z\rangle+\langle[z,x],y\rangle+\langle[z,y],x\rangle.
	\end{equation}
	\noindent Let $A\in\mathrm{End}(\g)$, and set $\LS^\g_x A:=[\LS^\g_x,A]$. We say that $A$ is a \textit{Codazzi operator}, if it is $\met$-symmetric and satisfies the \emph{algebraic Codazzi equation}:
	\begin{equation}
		\label{Codazzialg}
	(\LS^\g_x A)(y)=(\LS^\g_y A)(x),\qquad\forall\,x,y\in\g.
	\end{equation}
	\noindent On the other hand, we say that $A$ is ($\LS^\g$-)\emph{parallel} if $\LS^\g_x A=0$ for any $x\in\g$. The purpose of the present paper is to prove the following result:
	\begin{maintheorem}\label{theomain2}
		\refstepcounter{theorem}\label{thm:main}
	Let $(\g,\met)$ be a Euclidean solvable Lie algebra and $A\in\mathrm{End}(\g)$ a Codazzi operator. Then $A$ is parallel.
	\end{maintheorem}
	\noindent The definition of a Codazzi operator, in this algebraic setting, is of geometric origin. More precisely, for a smooth Riemannian manifold $(M,\mathrm{g})$ with Levi-Civita connection $\nabla^M$, a \textit{Codazzi tensor field} on $(M,\mathrm{g})$ is a $g$-symmetric $(1,1)$-tensor field $T$ on $M$, satisfying the \textit{Codazzi} equation:
	\begin{equation*}
		\label{Codazzigeo}
	(\nabla^M_X T)(Y)=(\nabla^M_Y T)(X),\qquad\forall\, X,Y\in\mathcal{X}(M).
	\end{equation*}
	\noindent The tensor field $T$ is said to be ($\nabla^M$-)\emph{parallel} if it satisfies $\nabla^M T=0$. The problem of deciding whether a Codazzi tensor field is parallel in different contexts has attracted particular attention over the years (see \cite{Bourg,Datri,Der0,Der,Reb}). For instance, the special case where the Ricci endomorphism of $(M,\mathrm{g})$ is a Codazzi tensor field, has been extensively studied since it corresponds to the setting of a Riemannian manifold with harmonic curvature (see \cite{AbBo,Bourg,BoDaNa,Der,Gry,Peng}). The implication "Codazzi$\implies$Parallel" fails to hold for arbitrary manifolds, even for the Ricci endomorphism and a counter-example was constructed by Derdzinski in \cite{Der0}. Nevertheless, it was conjectured that any Riemannian homogeneous manifold $(M,\mathrm{g})$ with harmonic curvature must have parallel Ricci tensor (cf. \cite{AbBo}).\\$\ $\\
	\noindent To see precisely where our definition comes into play, one must consider the case of a Riemannian Lie group $(G,\mathrm{g})$. In this setting, several results have been established, we state two, which are directly relevant to our work:
	\begin{theorem}{\textnormal{\cite[Theorem 1.1.]{AbBo}}}
		\label{thBo}
		Let $(G,\mathrm{g})$ be a connected, solvable Riemannian Lie group with Codazzi Ricci endomorphism $\mathrm{Ric}$. Then $\nabla^G\mathrm{Ric}=0$.
	\end{theorem}
	\begin{theorem}{\textnormal{\cite[Proposition 2.]{Datri}}}
		\label{thDa}
		Let $(G,\mathrm{g})$ be a connected Riemannian Lie group with Lie algebra $\g$. If either $G$ is nilpotent or $\g$ is split-solvable, then every left-invariant Codazzi tensor field of $(G,\mathrm{g})$ is parallel.
	\end{theorem}
	 \noindent Let $(G,\mathrm{g})$ be a Riemannian Lie group, then set $\g:=\mathrm{Lie}(G)$ and $\met:=\mathrm{g}_e$. The correspondence $T\rightarrow T_e$, which evaluates a left-invariant $(1,1)$-tensor field $T$ on $G$ at the identity element $e\in G$, is bijective onto $\mathrm{End}(\g)$, and sends left-invariant Codazzi tensor fields of the Riemannian Lie group $(G,\mathrm{g})$ onto Codazzi operators of the Euclidean Lie algebra $(\g,\met)$ in the sense of \eqref{Codazzialg}, moreover $T$ is $\nabla^G$-parallel if and only if $T_e$ is $\LS^\g$-parallel. Our Main Theorem has therefore the following geometric restatement, which generalizes Theorems \ref{thBo} and \ref{thDa}:
	\begin{corollary}\label{comain}
	Let $(G,\mathrm{g})$ be a connected, solvable, Riemannian Lie group and let $A$ be a left-invariant Codazzi tensor field on $(G,\mathrm{g})$. Then $A$ is parallel.
	\end{corollary}
	\noindent The paper is organized as follows: In Section \ref{Prelim}, we fix the notations adopted throughout the rest of the paper and do a quick survey of the set of results immediately related to our work, these are mainly found in \cite{AbBo,Datri}, in particular, Propositions \ref{prepr1}, \ref{proporep}, \ref{propolemmamain1} and Corollary \ref{preco2} are directly referenced in the final proof. Section \ref{S2} is then dedicated to the proof of the main theorem, it relies on Lemma \ref{lemmatech} which is proved as well.
	\section{Preliminaries}\label{Prelim}
	Before proceeding to the main course of this section we shall fix some general notations: Let $(V,\met)$ be a Euclidean vector space, and $W\subset V$ a vector subspace, we shall denote $\iota_W:W\longrightarrow V$ the inclusion map, $\pr_W:V\longrightarrow W$ the orthogonal projection on $W$ and for $x\in V$, we set $x_W$ its $W$-component relative to the orthogonal splitting $V=W\oplus W^\perp$, namely $x_W:=\pr_W(x)$. Given $A\in\mathrm{End}(V)$ and $\lambda$ a real eigenvalue of $A$, we shall denote $V_\lambda(A)$ its $\lambda$-eigenspace. The Lie algebra consisting of $\met$-skew-symmetric endomorphisms of $V$ shall be denoted $\mathrm{so}(V,\met)$.\\$\ $\\ 
	For an arbitrary finite-dimensional Lie algebra $\g$, its nilradical shall be denoted $\mathfrak{nilrad}(\g)$  i.e. the (unique) maximal nilpotent ideal of $\g$, recall that $\ad_x$ is a nilpotent endomorphism of $\g$ for any $x\in\mathfrak{nilrad}(\g)$ (e.g. \cite[Theorem 3.8.3.]{Var}). In case $\g$ is solvable, we also have $[\g,\g]\subset\mathfrak{nilrad}(\g)$ (see \cite[Corollary 3.8.4.]{Var}). \\$\ $\\
	For the remainder of this section, we fix a Euclidean Lie algebra $(\g,\met)$ with Levi-Civita product $\LS^\g$ and let $A\in\mathrm{End}(\g)$ be a $\met$-symmetric endomorphism. By the spectral theorem, $A$ is diagonalizable with real eigenvalues and pairwise orthogonal eigenspaces, in other words, if $\lambda_1,\dots,\lambda_r\in\R$ are the distinct eigenvalues of $A$ and $\g_i:=\g_{\lambda_i}(A)$ its $\lambda_i$-eigenspace for $i\in\{1,\dots,r\}$, then:
	$$ \g=\g_1\overset{\perp}{\oplus}\dots\overset{\perp}{\oplus}\g_r.$$
	For the sake of convenience, we shall write $\pr_j$ as a shorthand for $\pr_{\g_j}$ and use $x_j$ to denote $x_{\g_j}$, the induced Euclidean inner-product on $\g_j$ shall be denoted $\met_j$. Given $x,y\in\g$, we shall use the notation $x\cdot y:=\LS^\g_x y$ when there is no ambiguity. Finally, when $r=1$, one has $A=\lambda\mathrm{Id}_\g$, and so $A$ is trivially parallel, therefore for all intents and purposes, we assume in what follows that $r\geq 2$. The subsequent result has been established in \cite{AbBo,Datri}:
	\begin{proposition}
		\label{prepr1}
	The endomorphism $A$ is a Codazzi operator if and only if either one of the following equivalent conditions holds:
	\begin{enumerate}
		\item For any $i,j,k\in\{1,\dots,r\}$ and any $(x,y,z)\in\g_i\times\g_j\times\g_k$,
		\begin{equation}
			\label{preeq1}
			(\lambda_i-\lambda_j)\langle \LS^\g_{x} y,z\rangle=(\lambda_i-\lambda_k)\langle [x,y],z\rangle.
		\end{equation}

		\item For any $i,j,k\in\{1,\dots,r\}$ and any $(x,y,z)\in\g_i\times\g_j\times\g_k$,
		\begin{equation}
			\label{preeq2}
			(\lambda_i-\lambda_k)^2\langle [x,y],z\rangle+(\lambda_i-\lambda_j)^2\langle [x,z],y\rangle=0.
		\end{equation}
	\end{enumerate}
	\end{proposition}
	\noindent Setting $i=k\neq j$ in equation \eqref{preeq1} and then $j=k\neq i$ in equation \eqref{preeq2} leads to the following consequences, which have also been established in \cite{AbBo} (and \cite{Datri} as well):
	\begin{corollary}
		\label{preco1}
		Assume that $A$ is a Codazzi operator, then the following holds:
		\begin{enumerate}
			\item Each eigenspace $\g_i$ is a totally geodesic subspace of $\g$, i.e. $\g_i\cdot\g_i\subset\g_i$, in particular, $\g_i$ is a Lie subalgebra of $\g$. One also has $\g_i\cdot\g_i^\perp\subset\g_i^\perp$.
			\item For any $x\in\g_i$ and any $y,z\in\g_j$ with $i\neq j$, the following equation holds:
			\begin{equation}
				\label{preeq3}
				\langle [x,y],z\rangle+\langle[x,z],y\rangle=0.
			\end{equation}
			In other words $(\pr_j\circ\ad)(\g_i)\subset \mathfrak{so}(\g_j,\met_j)$.
		\end{enumerate}
	\end{corollary}
	\noindent Next, we provide some necessary and sufficient conditions on the eigenspaces $\g_i$, for $i\in\{1,\dots,r\}$, in order for $A$ to be parallel. These results can be consulted in \cite{AbBo} (see also \cite{BoDaNa,Reb}).
	\begin{proposition}
	\label{prepr2}
	The endomorphism $A$ is parallel if and only if either one of the following equivalent conditions holds:
	\begin{enumerate}
		\item For any $i,j\in\{1,\dots,r\}$,\, $\g_i\cdot\g_j\subset\g_j$.
		\item For any $i,j\in\{1,\dots,r\}$,\, $[\g_i,\g_j]\subset\g_i+\g_j$ and\, $(\pr_j\circ\ad)(\g_i)\subset \mathfrak{so}(\g_j,\met_j)$ whenever $i\neq j$.
	\end{enumerate}
	\end{proposition}
	\noindent In view of \eqref{preeq2} and Corollary \ref{preco1}, the previous proposition provides the exact requirement that a Codazzi operator needs to satisfy in order to be parallel:
	\begin{corollary}
		\label{preco2}
		Assume that $A$ is a Codazzi operator. Then $A$ is parallel if and only if for any pairwise distinct indices $i,j,k\in\{1,\dots,r\}$, one has $\langle[\g_i,\g_j],\g_k\rangle=0$.
	\end{corollary}
	\noindent It is clear that $A-\lambda_i\mathrm{Id}_{\g}$ is $\met$-symmetric and that $(A-\lambda_i\mathrm{Id}_{\g})_{|\g_i^\perp}$ defines a vector space automorphism of $\g_i^\perp$ for any $i\in\{1,\dots,r\}$. This gives rise to a Euclidean inner product $$\llangle\;,\;\rrangle_i:\g_i^\perp\times\g_i^\perp\longrightarrow\R,\qquad\llangle y,z\rrangle_i:=\langle (A-\lambda_i\mathrm{Id}_{\g})^2(y),z\rangle.$$
	On the other hand, for any $x\in\g_i$, set $\rho_i(x):=\pr_{\g_i^\perp}\circ\ad_x\circ\iota_{\g_i^\perp}$, this gives rise to a linear map $\rho_i:\g_i\longrightarrow\mathrm{End}(\g_i^\perp)$. It is worth mentioning that both of these notions are already present in \cite{AbBo} and \cite{Datri}, although in a slightly different form. The following intermediary result, can be compared with \cite[Proposition 3.1.]{AbBo}. For the sake of completeness, we shall nevertheless provide its full proof.
	\begin{proposition}
	\label{proporep}
	Assume $A$ is a Codazzi operator. Then, for any $i\in\{1,\dots,r\}$, $\rho_i$ is a Lie algebra representation of $\g_i$.  Moreover,
	$$\rho_i(\g_i)\subset\mathfrak{so}(\g_i^\perp,\llangle\;,\;\rrangle_i)\quad\text{and}\quad \rho_i(\mathfrak{nilrad}(\g)\cap\g_i)=0.$$
	\begin{proof}
	Denote $\mathrm{End}_i(\g):=\{\varphi\in\mathrm{End}(\g),\;\;\varphi(\g_i)\subset\g_i\}$ and set $\phi_i:=\pr_{\g_i^\perp}\circ\phi\circ\iota_{\g_i^\perp}$ for every $\phi\in\mathrm{End}(\g)$. Then, for any $\varphi,\psi\in\mathrm{End}_i(\g)$ and any $y\in\g_i^\perp$, $\varphi(\psi(y)_{\g_i})_{\g_i^\perp}=0$, or equivalently, $\varphi(\psi(y)_{\g_i^\perp})_{\g_i^\perp}=\varphi(\psi(y))_{\g_i^\perp}$. Thus, for $y,z\in\g_i^\perp$, we have:
	$$\langle (\varphi_i\circ\psi_i)(y),z\rangle=\langle \varphi(\psi_i(y)),z\rangle=\langle\varphi(\psi(y)_{\g_i^\perp}),z\rangle=\langle\varphi(\psi(y)),z\rangle=\langle (\varphi\circ\psi)(y),z\rangle,$$
	in other words $(\varphi\circ\psi)_i=\varphi_i\circ\psi_i$. Since $\mathrm{End}_i(\g)$ is a subalgebra of $\mathrm{End}(\g)$ when endowed with the composition of linear maps, one can prove, by an inductive argument, that $(\varphi^k)_i=(\varphi_i)^k$ for any $k\in\mathbb{N}^*$. Now choose $x\in\g_i$. Using the fact that $A$ is a Codazzi operator, we have $\ad_x(\g_i)\subset\g_i$ i.e. $\ad_x\in\mathrm{End}_i(\g)$. Further, $\rho_i(x)=(\ad_x)_i$. In view of our previous discussion, setting $\varphi:=\ad_{x_1}$ and $\psi:=\ad_{x_2}$ for $x_1,x_2\in\g_i$ in the notations above gives that $\rho_i(x_1)\circ\rho_i(x_2)=(\ad_{x_1}\circ\ad_{x_2})_i$, and so:
	$$\big[\rho_i(x_1),\rho_i(x_2)\big]=\big[\ad_{x_1},\ad_{x_2}\big]_i=\big(\ad_{[x_1,x_2]}\big)_i=\rho_i([x_1,x_2]),$$
	proving $\rho_i$ is a Lie algebra representation of $\g_i$. We also get that $\rho_i(x)^k=(\ad_x^k)_i$ for any $x\in\g_i$ and any $k\in\mathbb{N}^*$. If we now take $x\in\mathfrak{nilrad}(\g)\cap\g_i$, then $\ad_x$ is a nilpotent endomorphism of $\g$ and consequently $\rho_i(x)^\ell=0$ for some $\ell\in\mathbb{N}^*$. In addition, using Equation \eqref{preeq2}, we obtain that for any $x\in\g_i$, and $y,z\in\g_i^\perp$: 
		$$\llangle\rho_i(x)(y),z\rrangle_i=\sum_{\substack{j\neq i\\k\neq i}}(\lambda_k-\lambda_i)^2\langle [x,y_j],z_k\rangle=-\sum_{\substack{j\neq i\\k\neq i}}(\lambda_j-\lambda_i)^2\langle [x,z_k],y_j\rangle=-\llangle\rho_i(x)(z),y\rrangle_i.$$
		Therefore, $\rho_i(\g_i)\subset\mathfrak{so}(\g_i^\perp,\llangle\;,\;\rrangle_i)$. Our previous argument shows that $\rho_i(x)$ is nilpotent for $x\in\mathfrak{nilrad}(\g)\cap\g_i$, and being $\llangle\;,\;\rrangle_i$-skew-symmetric, it must vanish. Put differently, we conclude that $\rho_i(\mathfrak{nilrad}(\g)\cap\g_i)=0$.
	\end{proof}
	\end{proposition}
	\noindent The following curvature-type obstructions, related to the existence of Codazzi operators, are of central importance to our paper and were established by D'Atri.
	\begin{proposition}{\textnormal{\cite[Proposition 3.]{Datri}}}
		\label{prdatri1}
	Assume that $A\in\mathrm{End}(\g)$ is a Codazzi, non-parallel, operator. Then $(\g,\met)$ has both strictly positive and strictly negative sectional curvatures.
	\end{proposition}
	\noindent For a detailed account on the different curvature operators of Euclidean Lie algebras as well as the precise definitions, \cite{Milnor} is a standard reference.
	\begin{proposition}{\textnormal{\cite[Proposition 4.]{Datri}}}
		\label{prdatri2}
	Assume that $A$ is a Codazzi operator, let $\mathrm{s}$ be the scalar curvature of $(\g,\met)$ and $\mathrm{s}_i$ the scalar curvature of $(\g_i,\met_i)$. Then: $$\mathrm{s}=\mathrm{s}_1+\dots+\mathrm{s}_r.$$
	\end{proposition}
	\noindent An obvious consequence of Proposition \ref{prdatri1} can be stated as follows:
	\begin{corollary}
		\label{colemmamain1}
		Every Codazzi operator of a flat Euclidean Lie algebra is parallel.
	\end{corollary}
	\noindent We close this section with a generalization of the previous result, which will play a fundamental role in the proof of our main theorem:
	\begin{proposition}
		\label{propolemmamain1}
	Assume that $\g$ is solvable, $A$ is a Codazzi operator and every eigenspace of $A$ is flat. Then, $(\g,\met)$ is flat, and consequently, $A$ is parallel.
	\end{proposition}
	\begin{proof}
		Denote $\mathrm{s}$ the scalar curvature of $(\g,\met)$ and for $i=1,\dots,r$, let $\mathrm{s}_i$ be the scalar curvature of $(\g_i,\met_i)$. Proposition \ref{prdatri2} gives that:
		\begin{equation}
		\label{eqpropolemmamain1}
		\mathrm{s}=\mathrm{s}_1+\dots+\mathrm{s}_r.
		\end{equation} 
		Since $(\g_i,\met_i)$ is flat, then $\mathrm{s}_i=0$ for all $i\in\{1,\dots,r\}$, and so $\mathrm{s}=0$ follows directly from \eqref{eqpropolemmamain1}. Given that $(\g,\met)$ is a solvable, Euclidean Lie algebra, it is necessarily flat by \cite[Theorem 3.1.]{Milnor}. Corollary \ref{colemmamain1} then shows that $A$ is parallel.
	\end{proof} 
	\section{Proof of the main result}\label{S2}
	 \noindent The proof of the Main Theorem relies on the following technical Lemma:
	\begin{lemma}
		\label{lemmatech}
	Let $(\g,\met)$ be a Euclidean Lie algebra and $\mathfrak{n}$ an ideal of $\g$. Consider the bilinear map: $$[\;,\;]_{\n^\perp}:\n^\perp\times\n^\perp\rightarrow\n^\perp,\quad(x,y)\mapsto[x,y]_{\n^\perp}.$$ 
	Set $\h:=(\n^\perp,[\;,\;]_{\n^\perp})$, and let $A$ be a $\met$-symmetric endomorphism of $\g$. The following assertions hold:
	\begin{enumerate}
		\item $\h$ is a Lie algebra isomorphic to $\g/\n$ and its Levi-Civita product $\LS^\h:\h\times\h\rightarrow\h$ with respect to the induced inner product $\met_{|\h\times\h}$ is given by:
		\begin{equation}\label{TL1}
			\LS^\h_u v=(\LS^\g_u v)_{\h},\qquad\forall\,u,v\in\h.
		\end{equation}
		\item Assume $A(\n)\subset\n$ and $[V,V]\subset\n$ for any eigenspace $V$ of $A$. Then, $A(\h)\subset\h$, and every eigenspace of $A_{|\h}:\h\to\h$ is an abelian Lie subalgebra of $\h$.
		\item Assume $A(\n)\subset\n$. Then, $$(\LS^\h_u A_{|\h})(v)=(\LS^\g_u A)(v)_{\h},\qquad\forall\,u,v\in\h.$$
		Consequently, if $A$ is a Codazzi operator, then $A_{|\h}$ is a Codazzi operator on $(\h,\met_{|\h\times\h})$.
	\end{enumerate}
	\end{lemma}
	\begin{proof}
	Let $\pi:\g\longrightarrow\g/\n$ be the quotient map. Since $\pi_{|\n^\perp}:\n^\perp\longrightarrow\g/\n$ is a linear isomorphism, the pullback $[\;,\;]_0:=\pi_{|n^\perp}^*([\;,\;]_{\g/\n})$ of the quotient Lie algebra structure $[\;,\;]_{\g/\n}$ defines a Lie bracket on $\n^\perp$. Explicitly, $[u,v]_0=\pi_{|\n^\perp}^{-1}([\pi(u),\pi(v)]_{\g/\n})$ for any $u,v\in\n^\perp$. On the other hand, we have:
	$$\pi_{|\n^\perp}([u,v]_{\n^\perp})=\pi([u,v]_{\n^\perp})=\pi([u,v])=[\pi(u),\pi(v)]_{\g/\n}=\pi_{|\n^\perp}([u,v]_0),$$
	this proves $[\;,\;]_0=[\;,\;]_{\n^\perp}$, establishes that $[\;,\;]_{\n^\perp}$ is a Lie bracket, and $\h$ is isomorphic to the quotient Lie algebra $\g/\n$. Clearly, $\langle [u,v]_{\n^\perp},w\rangle=\langle [u,v],w\rangle$ for any $u,v,w\in\h$, and so by Koszul's formula \eqref{koszul}:
	\begin{align*}
		2\langle \LS^\h_u v,w\rangle&=\langle [u,v]_{\n^\perp},w\rangle+\langle [w,u]_{\n^\perp},v\rangle+\langle [w,v]_{\n^\perp},u\rangle\\
		&= \langle [u,v],w\rangle+\langle [w,u],v\rangle+\langle [w,v],u\rangle\\
		&= 2\langle \LS^\g_u v,w\rangle.
	\end{align*}
	 Therefore, $\LS^\h_u v=(\LS^\g_u v)_{\h}$. For the second assertion, since $A(\n)\subset\n$, then by the $\met$-symmetry of $A$, we get $A(\h)\subset\h$. In other words, $\h$ is $A$-stable, and so any eigenspace $E$ of $A_{|\h}$ is a vector subspace of some eigenspace $V$ of $A$. Under the assumption $[V,V]\subset\n$, it follows that $[E,E]\subset\n$, or equivalently, $[E,E]_{\n^\perp}=0$. This finishes the proof of the second assertion. For the last assertion, assume that $A$ is a Codazzi operator and $A(\n)\subset\n$. Then, $A(\h)\subset\h$ and consequently $A(w_\h)=A(w)_\h$ for any $w\in\g$. From \eqref{TL1}, we get:
	 $$ (\LS^\h_u A_{|\h})(v)=\big(\LS^\g_u (A(v))\big)_\h-A\big((\LS^\g_u v)_\h\big)=\big(\LS^\g_u (A(v))\big)_\h-A(\LS^\g_u v)_\h=(\LS^\g_u A)(v)_\h,$$
	 for any $u,v\in\h$. Hence,
	 $$(\LS^\h_u A_{|\h})(v)-(\LS^\h_v A_{|\h})(u)=\Big((\LS^\g_u A)(v)-(\LS^\g_v A)(u)\Big)_\h=0.$$ As a result, $A_{|\h}$ is a Codazzi operator on $(\h,\met_{|\h\times\h})$.
	\end{proof}
	\noindent We can now address the proof of the main theorem, we shall adopt the notations introduced in the preliminary section.
	\begin{proof}[Proof of the Main Theorem] 
	Set $\n_i:=\g_i\cap[\g,\g]$, with $\g_1,\dots,\g_r$ the distinct eigenspaces of $A$. We claim that for each $i\in\{1,\dots,r\}$, $\n_i$ is an ideal of $\g$. Indeed, $[\n_i,\g_i]\subset\g_i$ follows from the fact that $\g_i$ is a Lie subalgebra of $\g$ and $[\n_i,\g_i]\subset[\g,\g]$. On the other hand, it is clear that $[\n_i,\g_i^\perp]\subset[\g,\g]$, and since $\g$ is solvable, we have $[\g,\g]\subset\mathfrak{nilrad}(\g)$ and so $\rho_i(\n_i)=0$ according to Proposition \ref{proporep}. In other words, $[\n_i,\g_i^\perp]_{\g_i^\perp}=0$ by definition of $\rho_i$, or equivalently, $[\n_i,\g_i^\perp]\subset\g_i$. This proves the claim. Next, put $\n:=\n_1\oplus\dots\oplus\n_r$, then $\n$ is an ideal of $\g$ as well. Since $A_{|\g_i}$ is proportional to $\mathrm{Id}_{\g_i}$, then $A(\n_i)\subset\n_i$ for all $i\in\{1,\dots,r\}$, and therefore $A(\n)\subset\n$. Using Lemma \ref{lemmatech}, we deduce that $\h=(\n^\perp,[\;,\;]_{\n^\perp})$ is a Lie algebra isomorphic to $\g/\n$, hence solvable. Moreover, $A_{|\h}$ is a Codazzi operator on $(\h,\met_{|\h\times\h})$ with abelian eigenspaces. Applying Proposition \ref{propolemmamain1} shows that $A_{|\h}$ is parallel. On the other hand, since $A(\n)\subset\n$, $A(\h)\subset\h$ and $\g=\n\oplus\h$, it follows that $\g_i=\n_i\oplus\h_i$, where $\h_i:=\g_i\cap\h$. Note that, each $\h_i$ for $i\in\{1,\dots,r\}$, is either trivial or an eigenspace of $A_{|\h}$, in particular we have $\h=\h_1\oplus\dots\oplus\h_r$. Corollary \ref{preco2} and the fact that $A_{|\h}$ is parallel show that for any pairwise distinct indices $i,j,k\in\{1,\dots,r\}$, one has:
	$$\langle [\h_i,\h_j],\h_k\rangle=\langle [\h_i,\h_j]_{\n^\perp},\h_k\rangle=0.$$
	Further, since $\n_i$ is an ideal of $\g$, then $\langle [\n_i,\h_j],\h_k\rangle=0$ as well, which proves, in view of the previous discussion, that $\langle [\g_i,\h_j],\h_k\rangle=0$. Again, using that $\n_j$ is an ideal of $\g$, we get $\langle [\g_i,\n_j],\h_k\rangle=0$, and so, by combining both of these equalities, we deduce that $\langle [\g_i,\g_j],\h_k\rangle=0$. Finally, let $x\in\g_i$, $y\in\g_j$ and $z\in\n_k$, using that $A$ is a Codazzi operator, together with Proposition \ref{prepr1}, we obtain that:
	\begin{equation}
		\label{eqfinal}
(\lambda_i-\lambda_k)^2\langle[x,y],z\rangle+(\lambda_i-\lambda_j)^2\langle[x,z],y\rangle=0,
	\end{equation}
	here $\lambda_\ell$ denotes the eigenvalue of $A$ corresponding to the eigenspace $\g_\ell$. Since $\n_k$ is an ideal of $\g$, we have $[x,z]\in\n_k$, and so $\langle [x,z],y\rangle=0$ as $j\neq k$. Using that $i\neq k$, and hence $\lambda_i\neq\lambda_k$, equation \eqref{eqfinal} leads to $\langle [x,y],z\rangle=0$. Thus $\langle [\g_i,\g_j],\n_k\rangle=0$, and since $\langle [\g_i,\g_j],\h_k\rangle=0$ was already established, we conclude that $\langle [\g_i,\g_j],\g_k\rangle=0$, which, by Corollary \ref{preco2}, is equivalent to $A$ being parallel.
	\end{proof}\vspace{2mm}
	
\noindent{\bf Acknowledgments.} The authors would like to express their sincere gratitude to Abdelhak Abouqateb (Cadi Ayyad University, Morocco) for his many insightful and constructive comments, which significantly improved the presentation of this paper.\\

\noindent{\textbf{Conflicts of interest.}} The authors declare that they have no competing interests.\vspace{1mm}

\noindent{\textbf{Funding.}} The authors received no financial support for this work.\vspace{1mm}

\noindent{\textbf{Data availability.}} Not applicable to this work.

	\bibliographystyle{amsplain}

\end{document}